\documentclass[11pt]{amsart}
\usepackage{amsmath,amssymb,amsthm}
\usepackage[margin=1.15in]{geometry}
\usepackage{enumitem}
\usepackage{xcolor}
\usepackage[colorlinks=true,linkcolor=blue!50!black,citecolor=blue!50!black]{hyperref}

\newtheorem{theorem}{Theorem}[section]
\newtheorem{lemma}[theorem]{Lemma}
\newtheorem{proposition}[theorem]{Proposition}
\newtheorem{corollary}[theorem]{Corollary}
\newtheorem{maintheorem}{Theorem}

\theoremstyle{definition}
\newtheorem{definition}[theorem]{Definition}
\newtheorem{example}[theorem]{Example}

\theoremstyle{remark}
\newtheorem{remark}[theorem]{Remark}

\makeatletter
\@namedef{subjclassname@2020}{\textup{2020} Mathematics Subject Classification}
\makeatother

\newcommand{\R}{\mathbb{R}}
\newcommand{\Q}{\mathbb{Q}}
\newcommand{\Z}{\mathbb{Z}}
\newcommand{\N}{\mathbb{N}}
\newcommand{\Rhat}{\widehat{\mathbb{R}}}
\newcommand{\sg}[1]{\langle #1\rangle}
\newcommand{\id}{\mathrm{id}}
\newcommand{\Fix}{\mathcal{F}}
\newcommand{\PF}{\mathcal{PF}}
\newcommand{\Pal}{\mathrm{Pal}}
\newcommand{\Orb}{\mathcal{O}}
\newcommand{\cl}[1]{\overline{#1}}
\DeclareMathOperator{\SL}{SL}

\title[Semigroups of LFTs and palindromic fixed points]{Dynamics of semigroup actions of linear fractional transformations (revised)}
\author{Mohammad Javaheri}
\address{Department of Mathematics and Statistics, Siena University\\ 515 Loudon Road, Loudonville, NY 12211, USA}
\email{mjavaheri@siena.edu}
\date{Revised, December 2026}

\begin{document}

\begin{abstract}
The positive rational numbers form the orbit of $1$ under the semigroup generated by $s(x)=x+1$ and $u(x)=x/(x+1)$. We show that the fixed points in $(0,\infty)$ of the elements of this semigroup are exactly the quadratic irrationals with negative algebraic conjugate, and that the fixed points in $(0,\infty)$ of its \emph{palindromic} elements are exactly the irrational numbers $\sqrt q$, $q\in\Q_{>0}$; the latter statement is a reformulation of Lagrange's theorem on the symmetry of the period of the continued fraction of $\sqrt q$. Motivated by this example, we study the fixed points of the elements of semigroups generated by an arbitrary pair of real linear fractional transformations acting on a proper interval, and by an arbitrary pair of affine maps acting on $\R$. We prove a general \emph{transfer principle} which propagates the density of palindromic fixed points along orbits, and use it to show that, for a $2$-generator semigroup $G$ of linear fractional (respectively affine) transformations not containing the identity, the following are equivalent: the fixed point set of $G$ is dense; the palindromic fixed point set of $G$ is dense; $G$ is non-commutative and acts topologically transitively. We also show that these actions are never Devaney chaotic on bounded intervals, and give an example of a Devaney chaotic $2$-generator semigroup of homeomorphisms of $[0,1]$.
\end{abstract}

\maketitle

\section{Introduction}

\subsection{Continued fractions as a semigroup orbit}
A finite continued fraction is an expression
\begin{equation}\label{eq:cf}
[a_0;a_1,\dots,a_m]=a_0+\cfrac{1}{a_1+\cfrac{1}{\ddots+\cfrac{1}{a_m}}},
\end{equation}
where $a_0\in\Z$ and $a_1,\dots,a_m$ are positive integers (the \emph{partial quotients}). The infinite continued fraction $[a_0;a_1,a_2,\dots]$ is the limit of $[a_0;a_1,\dots,a_m]$ as $m\to\infty$. Every finite continued fraction is rational, and every irrational number has a unique infinite continued fraction expansion \cite[\S1.3]{Hensley}, obtained by setting $x_0=x$ and $x_{n+1}=1/(x_n-\lfloor x_n\rfloor)$; then $x_n>1$ for $n\geq1$ and $x=[\lfloor x_0\rfloor;\lfloor x_1\rfloor,\lfloor x_2\rfloor,\dots]$.

An infinite continued fraction $x=[a_0;a_1,\dots]$ is \emph{periodic} if there are $k_0\ge 0$ and $\ell\geq1$ with $a_{k+\ell}=a_k$ for all $k\geq k_0$, and \emph{purely periodic} if one can take $k_0=0$; we then write $x=[\,\overline{a_0;a_1,\dots,a_{\ell-1}}\,]$. Euler proved that periodic continued fractions are quadratic irrationals, Lagrange proved the converse, and Galois \cite{Galois} proved that a quadratic irrational $x$ is purely periodic if and only if $x>1$ and its algebraic conjugate $x'$ lies in $(-1,0)$; moreover, in that case,
\begin{equation}\label{eq:galois}
x=[\,\overline{a_0;a_1,\dots,a_{\ell-1}}\,]\quad\Longrightarrow\quad -\frac1{x'}=[\,\overline{a_{\ell-1};a_{\ell-2},\dots,a_0}\,].
\end{equation}
See \cite[Ch.~1]{BCP} or \cite[\S\S 20--23]{Perron}.

Let
\[
r(x)=\frac1x,\qquad s(x)=x+1,\qquad u(x)=r s r(x)=\frac{x}{x+1}.
\]
Writing $s^n$ for the $n$-fold composition, one has, for $m\ge1$,
\begin{equation}\label{eq:cfword}
[a_0;a_1,\dots,a_{m-1},z]=s^{a_0}rs^{a_1}r\cdots s^{a_{m-1}}r(z),
\qquad
[a_0;a_1,\dots,a_m]=s^{a_0}rs^{a_1}r\cdots rs^{a_m-1}(1).
\end{equation}
Thus positive rationals form the orbit of $1$ under the semigroup $\sg{r,s}$. However, $r\circ r=\id$, so \emph{every} point is a fixed point of an element of $\sg{r,s}$, and fixed points carry no information about $\sg{r,s}$ itself. The natural object is the semigroup
\[
G_{\mathrm{cf}}=\sg{s,u},
\]
whose elements are the maps given by nonempty words in $r,s$ with an even number of letters $r$, no two of them adjacent (pair the letters $r$ consecutively and use $rs^kr=u^k$). It acts on the compact half-line $[0,\infty]\subset\Rhat=\R\cup\{\infty\}$, and the orbit of $1$ is precisely $\Q_{>0}$ (this is the Calkin--Wilf tree). Moreover, every orbit of a point $x\in(0,\infty)$ is dense, because $us^n(x)\to1$, the closure of an orbit is invariant, and the orbit of $1$ is dense.

The fixed points of $G_{\mathrm{cf}}$ are classical. If $x$ is purely periodic with an even period $(a_0,\dots,a_{\ell-1})$, then by \eqref{eq:cfword} $x$ is fixed by $s^{a_0}u^{a_1}s^{a_2}\cdots u^{a_{\ell-1}}$. Lagrange proved, moreover, that for a rational $q>1$ with $\sqrt q\notin\Q$,
\begin{equation}\label{eq:lagrange}
\sqrt q=[a_0;\,\overline{a_1,a_2,\dots,a_n,2a_0}\,],\qquad a_i=a_{n+1-i}\ (1\le i\le n),
\end{equation}
so the period, with its last term removed, is a palindrome \cite[Theorem 1.5.15]{BCP}. In the language of semigroups this says that $\sqrt q$ is a fixed point of a \emph{palindromic} word. Our first result shows that this property characterizes square roots.

\begin{maintheorem}\label{thm:A}
Let $G_{\mathrm{cf}}=\sg{s,u}$ act on $[0,\infty]$. Then:
\begin{enumerate}[label=\textup{(\alph*)}]
\item an element of $G_{\mathrm{cf}}$, written as $x\mapsto(\alpha x+\beta)/(\gamma x+\delta)$ with $\left(\begin{smallmatrix}\alpha&\beta\\ \gamma&\delta\end{smallmatrix}\right)\in\SL_2(\N)$, is palindromic in $s,u$ if and only if $\alpha=\delta$;
\item the fixed point set of $G_{\mathrm{cf}}$ is $\{0,\infty\}\cup\{x>0: x \text{ is a quadratic irrational and } x'<0\}$;
\item the palindromic fixed point set of $G_{\mathrm{cf}}$ is $\{0,\infty\}\cup\{\sqrt q: q\in\Q_{>0},\ \sqrt q\notin\Q\}$.
\end{enumerate}
\end{maintheorem}

\begin{example}\label{ex:15}
One has $\sqrt{15}/2=[1;\overline{1,14,1,2}]$, so $\sqrt{15}/2=[1;1,14,1,1+\sqrt{15}/2]$, and $\sqrt{15}/2$ is the fixed point of the palindromic word $srsrs^{14}rsrs=s\,u\,s^{14}\,u\,s$. Its matrix is $\left(\begin{smallmatrix}31&60\\16&31\end{smallmatrix}\right)$, whose fixed point satisfies $x^2=60/16=15/4$, in agreement with Theorem~\ref{thm:A}(a),(c).
\end{example}

\subsection{General \texorpdfstring{$2$}{2}-generator semigroups}
Theorem~\ref{thm:A} exhibits two density phenomena for $G_{\mathrm{cf}}$: all orbits of interior points are dense, and the palindromic fixed points are dense. We study the relation between these two phenomena for semigroups generated by two \emph{arbitrary} real linear fractional transformations.

\begin{definition}
A (real) \emph{linear fractional transformation} (LFT) is a map $x\mapsto (ax+b)/(cx+d)$ of $\Rhat$, where $a,b,c,d\in\R$ and $ad-bc\neq0$. An \emph{affine transformation} of $\R$ is a map $x\mapsto ax+b$ with $a\ne0$.
\end{definition}

The semigroup generated by $f$ and $g$ is denoted $\sg{f,g}$; it does not contain $\id$ unless some word in $f,g$ equals $\id$. A transitivity classification for these semigroups was obtained in \cite{J2010} (Theorems~\ref{thm:class-lft} and~\ref{thm:class-aff} below). Our main results are the following.

\begin{maintheorem}\label{thm:B}
Let $I\subsetneq\R$ be an interval with nonempty interior, let $f,g$ be linear fractional transformations with $f(I)\subseteq I$ and $g(I)\subseteq I$, and let $G=\sg{f,g}$.
\begin{enumerate}[label=\textup{(\roman*)}]
\item If $G$ acts topologically transitively on $I$ and $G$ is not commutative, then the palindromic fixed point set of $G$ is dense in $I$. More precisely, for every $\mu\in G\cup\{\id\}$, the set of points fixed by some $p\mu$, where $p$ is palindromic, is dense in $I$.
\item If $G$ acts topologically transitively on $I$ and $G$ is commutative, then $G$ has no fixed point in the interior of $I$.
\item If $\id\notin G$, then the following are equivalent: the fixed point set of $G$ is dense in $I$; the palindromic fixed point set of $G$ is dense in $I$; $G$ is non-commutative and acts topologically transitively on $I$.
\end{enumerate}
\end{maintheorem}

\begin{maintheorem}\label{thm:C}
Let $f,g$ be affine transformations of $\R$ and $G=\sg{f,g}$.
\begin{enumerate}[label=\textup{(\roman*)}]
\item If $G$ acts topologically transitively on $\R$ and is not commutative, then for every $\mu\in G\cup\{\id\}$ the fixed points of the maps $p\mu$, $p$ palindromic, are dense in $\R$; in particular $\PF_G$ is dense.
\item If $G$ acts topologically transitively and is commutative, then $\Fix_G$ is empty or a single point.
\item If $\id\notin G$, then the following are equivalent: $\Fix_G$ is dense in $\R$; $\PF_G$ is dense in $\R$; $G$ is non-commutative and acts topologically transitively.
\end{enumerate}
\end{maintheorem}

The common tool is a \emph{transfer principle} (Theorem~\ref{thm:transfer}): the property ``palindromic fixed points accumulate at $x$, even after twisting by an arbitrary element $\mu$'' is closed and forward invariant. It therefore spreads from a single point $t$ to the closure of its orbit. In Section~\ref{sec:devaney} we show that none of these actions on a bounded interval is Devaney chaotic, although they are transitive and have dense fixed points.

\subsection*{Organization}
Section~\ref{sec:prelim} collects preliminaries on semigroup actions and Section~\ref{sec:transfer} proves the transfer principle. Section~\ref{sec:contracting} treats semigroups of contractions of an interval, Section~\ref{sec:lft} proves Theorem~\ref{thm:B}, Section~\ref{sec:cf} proves Theorem~\ref{thm:A}, and Section~\ref{sec:affine} proves Theorem~\ref{thm:C}. Section~\ref{sec:devaney} discusses Devaney chaos.
\section{Preliminaries on semigroup actions}\label{sec:prelim}

Let $X$ be a metric space and let $G$ be a semigroup of continuous maps $X\to X$ under composition. We write $G^1=G\cup\{\id\}$, $fg=f\circ g$, and
\[
\Orb_G(x)=\{x\}\cup\{f(x): f\in G\},\qquad \Fix_G=\{x\in X:\ f(x)=x \text{ for some } f\in G\}.
\]
The action is \emph{hypercyclic} if some orbit is dense, and \emph{topologically transitive} if for all nonempty open $U,V\subseteq X$ there is $f\in G$ with $f(U)\cap V\ne\emptyset$. For a single map $T$ these are the classical notions, and Birkhoff's theorem \cite{GEP} asserts their equivalence for continuous maps of separable complete metric spaces without isolated points. The semigroup version is equally simple.

\begin{lemma}\label{lem:birkhoff}
Let $X$ be a second countable Baire space \textup{(}e.g.\ a separable complete metric space\textup{)} and $G$ any semigroup of continuous self-maps of $X$.
\begin{enumerate}[label=\textup{(\alph*)}]
\item If the action is topologically transitive, the set of points with dense orbit is a dense $G_\delta$ set.
\item If $X$ has no isolated points and the set of points with dense orbit is dense, the action is topologically transitive.
\end{enumerate}
\end{lemma}

\begin{proof}
(a) Let $\{V_k\}$ be a countable base. The set $W_k=\bigcup_{f\in G}f^{-1}(V_k)$ is open, and it is dense because $f(U)\cap V_k\ne\emptyset$ means $U\cap f^{-1}(V_k)\neq\emptyset$. Every point of $\bigcap_kW_k$ has a dense orbit.
(b) Given $U,V$, pick $x\in U$ with dense orbit. The set $V\setminus\{x\}$ is open and nonempty, so it contains some $f(x)$ with $f\in G$.
\end{proof}

\begin{definition}\label{def:pal}
Let $G$ be generated by $H\subseteq G$. An element $p\in G$ is \emph{palindromic} (relative to $H$) if $p=h_1h_2\cdots h_k$ with $h_i\in H$ and $h_i=h_{k+1-i}$ for all $i$. The set of palindromic elements is denoted $\Pal=\Pal(G,H)$. The \emph{palindromic fixed point set} is $\PF_G=\{x: p(x)=x\text{ for some }p\in\Pal\}$.
\end{definition}

Being palindromic is a property of a word. An element is palindromic if \emph{some} word representing it is palindromic. Note that $hph\in\Pal$ whenever $p\in\Pal$ and $h\in H$, and $h^n\in\Pal$ for $h\in H$.

\begin{remark}[Conjugation]\label{rem:conj}
If $\theta:X\to Y$ is a homeomorphism and $\hat f=\theta f\theta^{-1}$, then $\theta$ maps orbits, fixed points, and palindromic fixed points of $G$ onto those of $\hat G=\{\hat f: f\in G\}$ (relative to $\hat H$). It also preserves topological transitivity and commutativity. All density statements in this paper are therefore invariant under conjugation.
\end{remark}

\begin{remark}[Matrices]\label{rem:matrix}
The LFT $x\mapsto(ax+b)/(cx+d)$ is determined by the matrix $\left(\begin{smallmatrix}a&b\\c&d\end{smallmatrix}\right)$ up to a nonzero scalar factor, and composition corresponds to matrix multiplication. In particular, two LFTs commute if and only if their matrices commute up to a scalar. An LFT different from $\id$ has at most two fixed points in $\Rhat$. If an LFT $h\neq\id$ has two distinct finite fixed points $x_1,x_2\in\R$, its derivatives there satisfy $h'(x_1)h'(x_2)=1$, since $h$ is conjugate to $x\mapsto\lambda x$, $\lambda\ne1$, by an LFT sending $x_1,x_2$ to $0,\infty$. If $h$ has exactly one fixed point, which is finite (a parabolic map), the derivative there equals $1$.
\end{remark}

\section{The transfer principle}\label{sec:transfer}

Throughout this section, $G$ is a semigroup of continuous self-maps of a metric space $X$, generated by $H$. For $x\in X$ consider the property
\begin{quote}
$\mathsf P(x)$: for every neighborhood $U$ of $x$ and every $\mu\in G^1$ there exist $p\in\Pal$ and $y\in U$ with $p\mu(y)=y$.
\end{quote}
Taking $\mu=\id$, $\mathsf P(x)$ implies $x\in\cl{\PF_G}$.

\begin{lemma}\label{lem:Sclosed}
The set $S=\{x\in X: \mathsf P(x)\}$ is closed, and $f(S)\subseteq S$ for every $f\in G$.
\end{lemma}

\begin{proof}
Let $x_n\in S$ with $x_n\to x$. A neighborhood $U$ of $x$ is a neighborhood of $x_n$ for large $n$, so $\mathsf P(x)$ holds.

Let $x\in S$ and $h\in H$. Let $U$ be a neighborhood of $h(x)$ and $\mu\in G^1$. Then $V=h^{-1}(U)$ is a neighborhood of $x$ and $h\mu h\in G$. By $\mathsf P(x)$ there are $p\in\Pal$ and $y\in V$ with $p(h\mu h)(y)=y$. Put $z=h(y)\in U$. Then
\[
(hph)\mu(z)=h\big(p h\mu h(y)\big)=h(y)=z,
\]
and $hph\in\Pal$. Hence $h(x)\in S$. Since $H$ generates $G$, induction on word length gives $f(S)\subseteq S$ for all $f\in G$.
\end{proof}

\begin{theorem}[Transfer principle]\label{thm:transfer}
Suppose $\mathsf P(t)$ holds for some $t\in X$ whose orbit $\Orb_G(t)$ is dense. Then $\mathsf P(x)$ holds for every $x\in X$. In particular, for every $\mu\in G^1$ the set $\{y: p\mu(y)=y \text{ for some } p\in\Pal\}$ is dense in $X$, and $\PF_G$ is dense in $X$.
\end{theorem}

\begin{proof}
By Lemma~\ref{lem:Sclosed}, $S\supseteq\cl{\Orb_G(t)}=X$.
\end{proof}

\begin{remark}
If the action is topologically transitive, it is enough that $\mathsf P$ holds on a nonempty open set $W$. Indeed, $S$ is closed and forward invariant, and for any open $V$ there is $f\in G$ with $f(W)\cap V\neq\emptyset$; hence $S\cap V\ne\emptyset$, so $S$ is dense and therefore equal to $X$.
\end{remark}

The base point condition $\mathsf P(t)$ is easy to check on intervals.

\begin{lemma}\label{lem:base}
Let $X$ be homeomorphic to a compact interval, and suppose there are palindromic $p_n\in\Pal$ with $p_n\to t$ uniformly on $X$ \textup{(}i.e.\ $\sup_{x}d(p_n(x),t)\to0$\textup{)}. Then $\mathsf P(t)$ holds.
\end{lemma}

\begin{proof}
Identify $X$ with $[0,1]$ by a homeomorphism. Since a homeomorphism between compact metric spaces is uniformly continuous, uniform convergence $p_n\to t$ is not affected by this identification. Given a neighborhood $U$ of $t$, choose a compact interval $K\subseteq U$ that is a neighborhood of $t$ in $X$. For large $n$ we have $p_n(X)\subseteq K$. Hence, for every $\mu\in G^1$, the map $p_n\mu$ sends $K$ into $K$ and has a fixed point in $K$ by the intermediate value theorem.
\end{proof}

\begin{lemma}\label{lem:uniform}
Let $J$ be a compact interval and $h:J\to J$ continuous with $h(t)=t$. Each of the following conditions implies $h^n\to t$ uniformly on $J$:
\begin{enumerate}[label=\textup{(\alph*)}]
\item $|h(x)-h(y)|<|x-y|$ for all $x\ne y$ in $J$;
\item $h$ is monotone and $h^n(x)\to t$ for every $x\in J$.
\end{enumerate}
\end{lemma}

\begin{proof}
(a) This is a variant of Edelstein's theorem \cite{Edelstein}. For fixed $x$, the sequence $d_n(x)=|h^n(x)-t|$ is non-increasing; let $d$ be its limit. Choose a subsequence $h^{n_k}(x)\to z$. Then $|z-t|=d$ and $|h(z)-t|=\lim|h^{n_k+1}(x)-t|=d$. If $d>0$, then $|h(z)-h(t)|<|z-t|$ gives a contradiction. Hence $d_n\to0$ pointwise, and since $d_n$ is a non-increasing sequence of continuous functions on a compact set, the convergence is uniform by Dini's theorem.
(b) Here $h^n(J)$ is the interval with endpoints $h^n(\min J)$ and $h^n(\max J)$, both of which tend to $t$.
\end{proof}

\section{Contracting semigroups on an interval}\label{sec:contracting}

The following density result goes back to \cite{J2010}. We include a complete, self-contained proof, since its second step is the model for the arguments below.

\begin{theorem}\label{thm:contracting}
Let $I=[a,b]$ and let $G$ be generated by continuous maps $f_i:I\to I$, $i\in\Lambda$, such that:
\begin{enumerate}[label=\textup{(\roman*)}]
\item each $f_i$ is length-decreasing: $|f_i(x)-f_i(y)|<|x-y|$ for $x\neq y$;
\item $\{\max_I f_i,\min_I f_i\}=\{f_i(a),f_i(b)\}$ for each $i$;
\item $\bigcup_{i\in\Lambda}f_i(I)=I$.
\end{enumerate}
Then the $G$-orbit of every $x\in I$ is dense in $I$.
\end{theorem}

\begin{proof}
Let $C=\cl{\Orb_G(x)}$. Then $C$ is closed and $f_i(C)\subseteq C$ for all $i$.

\emph{Step 1: $a,b\in C$.} By (iii) and (ii) there are $i,j$ with $a\in\{f_i(a),f_i(b)\}$ and $b\in\{f_j(a),f_j(b)\}$. Recall from Lemma~\ref{lem:uniform}(a) that a length-decreasing map with a fixed point $t$ satisfies $h^n(y)\to t$ for all $y$.
\begin{itemize}
\item If $f_i(a)=a$ and $f_j(b)=b$, then $f_i^n(x)\to a$ and $f_j^n(x)\to b$.
\item If $f_i(b)=a$ and $f_j(b)=b$, then $f_j^n(x)\to b$, so $b\in C$ and $a=f_i(b)\in C$. The case $f_i(a)=a$, $f_j(a)=b$ is symmetric.
\item If $f_i(b)=a$ and $f_j(a)=b$, then $f_if_j$ and $f_jf_i$ are length-decreasing with $f_if_j(a)=a$ and $f_jf_i(b)=b$, and the first case applies.
\end{itemize}

\emph{Step 2: $C=I$.} Suppose not. Since $a,b\in C$, the set $I\setminus C$ is a countable disjoint union of open intervals $(c_k,d_k)$ with $c_k,d_k\in C$. Only finitely many have length larger than any given $\varepsilon>0$, so we may choose $A=(\xi,\eta)$ of maximal length. Pick a point of $A$. By (iii) it lies in some $f_i(I)$, which by (ii) is the interval with endpoints $f_i(a),f_i(b)\in C$. Since $A$ contains no point of $C$, we get $A\subseteq f_i(I)$. Assume $f_i(a)\le \xi<\eta\le f_i(b)$; the other orientation is symmetric. Let
\[
p=\sup\{y\in I: f_i(y)\le \xi\},\qquad q=\inf\{y\in[p,b]: f_i(y)\geq \eta\}.
\]
By continuity, $f_i(p)=\xi$, $f_i(q)=\eta$, and $p<q$. For $y\in(p,q)$ we have $\xi<f_i(y)<\eta$. Therefore $(p,q)\cap C=\emptyset$, because $y\in C$ would give $f_i(y)\in C\cap A$. By (i), $q-p>f_i(q)-f_i(p)=\eta-\xi$. So $(p,q)$ lies in a component of $I\setminus C$ that is longer than $A$, a contradiction.
\end{proof}

\begin{corollary}\label{cor:contracting}
Under the hypotheses of Theorem~\ref{thm:contracting}, with $H=\{f_i\}$, property $\mathsf P(x)$ holds for every $x\in I$. In particular, $\PF_G$ is dense in $I$.
\end{corollary}

\begin{proof}
In each case of Step 1 we exhibit $t$ and palindromic $p_n\to t$ uniformly, and then apply Lemmas~\ref{lem:base} and~\ref{lem:uniform}(a) together with Theorems~\ref{thm:contracting} and~\ref{thm:transfer}. If $f_i(a)=a$, take $t=a$ and $p_n=f_i^n$. If $f_j(b)=b$, take $t=b$ and $p_n=f_j^n$. In the remaining case, $f_i(b)=a$ and $f_j(a)=b$; take $t=a$ and $p_n=(f_if_j)^nf_i$, which is palindromic and satisfies $p_n(I)\subseteq (f_if_j)^n(I)\to\{a\}$ uniformly.
\end{proof}

\section{Semigroups of linear fractional transformations}\label{sec:lft}

\subsection{Interior fixed points are attracting}

\begin{lemma}\label{lem:attract}
Let $I\subsetneq\R$ be an interval with nonempty interior, and let $h\ne\id$ be an increasing LFT with $h(I)\subseteq I$ and a fixed point $x_0$ in the interior of $I$. Then $0<h'(x_0)<1$, and $h^n(x)\to x_0$ for every $x$ in the interior of $I$.
\end{lemma}

\begin{proof}
After conjugating by an LFT we may assume $I$ is bounded. Then $h$ is bounded on $I$, so its pole lies outside $J=\cl I=[p,q]$, and $h$ extends continuously to $J$ with $h(J)\subseteq J$. Put $\varphi(x)=h(x)-x$. Then $\varphi(p)\geq0$, $\varphi(q)\le0$, and $\varphi(x_0)=0$. Since $h\neq\id$, $\varphi$ has at most two zeros in $J$ (Remark~\ref{rem:matrix}).

If $h'(x_0)>1$, then $\varphi>0$ just to the right of $x_0$ and $\varphi<0$ just to the left. Together with the boundary signs, this forces zeros in both $[p,x_0)$ and $(x_0,q]$, which is too many. If $h'(x_0)=1$, then $x_0$ is the only fixed point of $h$ and it is a double zero of $\varphi$, so $\varphi$ does not change sign on $J$. The boundary signs then force $\varphi(p)=0$ or $\varphi(q)=0$, a second fixed point, which is a contradiction. Hence $0<h'(x_0)<1$.

If $h$ had a fixed point $x_1\in(x_0,q)$, then $h'(x_1)=1/h'(x_0)>1$. Then $\varphi>0$ just to the right of $x_1$, and $\varphi(q)\le0$ would yield a third zero. So $\varphi<0$ on $(x_0,q)$. For $x\in(x_0,q)$ the sequence $h^n(x)$ therefore decreases, stays above $x_0$, and converges to a fixed point in $[x_0,x)$, which must be $x_0$. The case $x\in(p,x_0)$ is symmetric.
\end{proof}

\begin{proposition}\label{prop:fix-trans}
Let $G$ be a semigroup of LFTs mapping a proper interval $I$ with nonempty interior into itself, and suppose $\id\notin G$. If $\Fix_G\cap I$ is dense in $I$, then every orbit of an interior point of $I$ is dense, and the action of $G$ is topologically transitive.
\end{proposition}

\begin{proof}
Let $x_0\in\Fix_G$ lie in the interior of $I$, with $h(x_0)=x_0$. If $h$ is decreasing, replace it by $h^2$, which is increasing and different from $\id$ because $\id\notin G$. By Lemma~\ref{lem:attract}, $x_0\in\cl{\Orb_G(x)}$ for every interior $x$. Hence $\cl{\Orb_G(x)}$ contains the dense set $\Fix_G\cap\mathrm{int}\,I$. Transitivity follows from Lemma~\ref{lem:birkhoff}(b).
\end{proof}

\begin{example}\label{ex:idneeded}
The hypothesis $\id\notin G$ cannot be dropped. Let $f(x)=1/x$ and $g(x)=4/x$ on $I=(0,\infty)$. Then $f^2=g^2=\id$, so every point of $I$ is fixed by the palindrome $ff$, and $\Fix_G=\PF_G=I$. On the other hand $gf(x)=4x$ and $fg(x)=x/4$, so every element of $G$ has the form $x\mapsto4^kx^{\pm1}$ with $k\in\Z$. Hence the orbit of $x$ is contained in the discrete set $\{4^kx,\ 4^k/x:\ k\in\Z\}$, and the action is not transitive. Likewise, $f(x)=-x$ and $g(x)=4-x$ give an affine example on $\R$: every point is fixed by $ff$, while all orbits lie in the discrete sets $\{\pm x+4k: k\in\Z\}$.
\end{example}

\subsection{The classification and the main theorem}
Let $[0,\infty]\subset\Rhat$ denote the compact half-line, which is homeomorphic to $[0,1]$ via $\theta(x)=1/(1+x)$. The following classification was obtained in \cite{J2010}.

\begin{theorem}[\cite{J2010}]\label{thm:class-lft}
Let $I\subsetneq\R$ be an interval and let $f,g$ be LFTs with $f(I),g(I)\subseteq I$. The orbit of some \textup{(}equivalently, every\textup{)} interior point of $I$ under $\sg{f,g}$ is dense in $I$ if and only if, after conjugation by an LFT which carries $\cl I$ onto $[0,\infty]$ and possibly interchanging $f$ and $g$, there are $a>0$, $b\ge1$ and $c\in[0,1]$ such that one of the following holds:
\begin{enumerate}[label=\textup{\Roman*.}, ref=\Roman*]
\item \textup{(i)} $a\geq1$, $b>1$ if $c=0$, and $f(x)=\dfrac{x}{x+a}$, $g(x)=bx+c$;\\
\textup{(ii)} $a,b>1$, $\ln a/\ln b\notin\Q$, and $f(x)=x/a$, $g(x)=bx$.
\item \textup{(i)} $b>1$ if $c=0$, and $f(x)=\dfrac{a}{x+a}$, $g(x)=bx+c$;\\
\textup{(ii)} $a\geq1$, and $f(x)=a/x$, $g(x)=bx+1$.
\item $ab\le1$ if $c=0$, and $f(x)=\dfrac a{x+a}$, $g(x)=c+\dfrac{ab}{x}$.
\end{enumerate}
Moreover, such an action is never weakly topologically mixing. In particular, for $2$-generator semigroups of LFTs on proper intervals, topological transitivity and hypercyclicity are equivalent.
\end{theorem}

For example, $G_{\mathrm{cf}}=\sg{u,s}$ is case~I(i) with $a=b=c=1$.

\begin{lemma}\label{lem:comm}
In Theorem~\ref{thm:class-lft}, the semigroup $\sg{f,g}$ is commutative exactly in case~I(ii). In that case, its only fixed points in $[0,\infty]$ are $0$ and $\infty$.
\end{lemma}

\begin{proof}
In case I(ii), the elements are $x\mapsto a^{-m}b^nx$ with $(m,n)\neq(0,0)$, and $a^{-m}b^n\neq1$ by irrationality. So the semigroup is commutative and fixes only $0$ and $\infty$. For the other cases, let $F,\Gamma$ be the matrices of $f,g$ and suppose $F\Gamma=\lambda\Gamma F$.

I(i): $F\Gamma=\left(\begin{smallmatrix}b&c\\ b&c+a\end{smallmatrix}\right)$ and $\Gamma F=\left(\begin{smallmatrix}b+c&ca\\ 1&a\end{smallmatrix}\right)$. Comparing entries gives $\lambda=b$ and $b=b(b+c)$, so $b+c=1$, i.e.\ $b=1,c=0$, which is excluded.

II(i): $F\Gamma=\left(\begin{smallmatrix}0&a\\ b&c+a\end{smallmatrix}\right)$ and $\Gamma F=\left(\begin{smallmatrix}c&ab+ca\\ 1&a\end{smallmatrix}\right)$. Then $c=0$, $\lambda=b$, $a=\lambda a$, so $b=1$, which is excluded.

II(ii): $F\Gamma=\left(\begin{smallmatrix}0&a\\ b&1\end{smallmatrix}\right)$ and $\Gamma F=\left(\begin{smallmatrix}1&ab\\ 1&0\end{smallmatrix}\right)$, which are never proportional.

III: $F\Gamma=\left(\begin{smallmatrix}a&0\\ c+a&ab\end{smallmatrix}\right)$ and $\Gamma F=\left(\begin{smallmatrix}ab&ca+a^2b\\ 0&a\end{smallmatrix}\right)$. Proportionality would force $c+a=0$, which is impossible.
\end{proof}

\begin{theorem}\label{thm:lft-main}
Let $G=\sg{f,g}$ be a topologically transitive, non-commutative semigroup of LFTs on a proper interval $I$, with $H=\{f,g\}$. Then, for every $\mu\in G^1$, the set of points $y\in I$ such that $p\mu(y)=y$ for some $p\in\Pal$ is dense in $I$. In particular, $\PF_G$ is dense in $I$.
\end{theorem}

\begin{proof}
Let $\cl I$ be the closure of $I$ in $\Rhat$. The maps $f,g$ extend continuously to $\cl I$. By Theorem~\ref{thm:class-lft}, Remark~\ref{rem:conj} and Lemma~\ref{lem:comm}, after conjugating by an LFT carrying $\cl I$ onto $[0,\infty]$, we may work on $X=[0,\infty]$ with $f,g$ as in I(i), II(i), II(ii) or III. All maps in these cases are continuous self-maps of $[0,\infty]$, and interior points of $[0,\infty]$ have dense orbits by Theorem~\ref{thm:class-lft}. It suffices to find $t\in[0,\infty]$ with $\mathsf P(t)$ and a dense orbit. Indeed, Theorem~\ref{thm:transfer} then gives $\mathsf P(x)$ for every $x\in[0,\infty]$. Applying $\mathsf P(x)$ at interior points $x$ with neighborhoods $U\subseteq(0,\infty)$ produces fixed points of the maps $p\mu$ in $(0,\infty)$ arbitrarily close to $x$, and pulling back by the conjugacy gives the claimed density in $I$.

\emph{Cases II(i) and III.} Here $f(x)=a/(x+a)$, which is decreasing and maps $[0,\infty]$ onto $[0,1]$. Its fixed points are the roots of $x^2+ax-a=0$. Let $t\in(0,1)$ be the positive root; the other root is negative. The map $f^2$ is an increasing LFT different from $\id$, and its only fixed point in $[0,\infty]$ is $t$ (a fixed point of $f^2$ is a fixed point of $f$, since $f^2$ has at most two fixed points and both fixed points of $f$ are already among them). Thus $f^{2n}(0)$ and $f^{2n}(\infty)$ converge monotonically to $t$. By Lemma~\ref{lem:uniform}(b), $f^{2n}\to t$ uniformly, so the palindromes $p_n=f^{n}$ converge to $t$ uniformly. Lemma~\ref{lem:base} gives $\mathsf P(t)$, and $t$ is interior.

\emph{Case II(ii).} Take $t=\infty$. Its orbit contains $g(f(\infty))=g(0)=1$, an interior point, so it is dense. The map $g(x)=bx+1$ is increasing with $g^n(0)\to\infty$, so $g^n\to\infty$ uniformly on $[0,\infty]$ by Lemma~\ref{lem:uniform}(b). Lemma~\ref{lem:base}, applied with the palindromes $p_n=g^n$, gives $\mathsf P(\infty)$. (Note that in this case $f^2=\id$, so every point is trivially a fixed point of the palindrome $ff$; the point of $\mathsf P$ is that it also controls the twisted palindromes $p\mu$.)

\emph{Case I(i).} Take $t=\infty$. Its orbit contains the interior point $f(\infty)=1$, so it is dense. Since $g^n$ need not converge to $\infty$ uniformly (when $c=0$, $g$ fixes $0$), we do not use Lemma~\ref{lem:base} and argue directly. Let $\mu\in G^1$ and $M>0$. Every element of $G$ is increasing and maps $(0,\infty]$ into $(0,\infty]$, so $\mu(M)>0$. Since $g^n(y)\to\infty$ for every $y>0$ (because $b>1$ or $c>0$), there is $n$ with $g^n\mu(M)\geq M$. The increasing map $g^n\mu$ then maps the interval $[M,\infty]$ into itself, so it has a fixed point there by the intermediate value theorem. Since $g^n$ is palindromic and the sets $[M,\infty]$ form a neighborhood base of $\infty$, $\mathsf P(\infty)$ follows.

The fixed point produced here may be $\infty$ itself, for instance when $\mu(\infty)=\infty$. This is allowed in $\mathsf P(\infty)$, and the propagated fixed points at interior points are genuine. For example, by the proof of Lemma~\ref{lem:Sclosed}, if $p\,f\mu f(y)=y$ with $y$ near $\infty$, then $z=f(y)$ is a point near $1=f(\infty)$ with $(fpf)\mu(z)=z$.
\end{proof}

\begin{remark}
The choice of base point matters. In case I(i) with $c=0$, both generators fix $0$, so the orbit of $0$ is not dense and $0$ cannot serve as $t$. The endpoint $\infty$, whose orbit enters the interior, is the natural choice in cases I(i) and II(ii). In cases II(i) and III we use instead the interior attracting fixed point of $f^2$.
\end{remark}

\begin{proof}[Proof of Theorem~\ref{thm:B}]
(i) is Theorem~\ref{thm:lft-main}. (ii) follows from Lemma~\ref{lem:comm}. For (iii), assume $\id\notin G$. If $\Fix_G$ is dense, then $G$ is transitive by Proposition~\ref{prop:fix-trans}, and non-commutative by (ii). If $G$ is transitive and non-commutative, then $\PF_G$ is dense by (i). Finally, $\PF_G\subseteq\Fix_G$.
\end{proof}

\section{The continued fraction semigroup: proof of Theorem~\ref{thm:A}}\label{sec:cf}

Let $S=\left(\begin{smallmatrix}1&1\\0&1\end{smallmatrix}\right)$ and $U=\left(\begin{smallmatrix}1&0\\1&1\end{smallmatrix}\right)$ be the matrices of $s$ and $u$, and let $\SL_2(\N)$ denote the matrices in $\SL_2(\Z)$ with nonnegative entries.

\begin{lemma}\label{lem:free}
Every $M\in\SL_2(\N)\setminus\{I\}$ is a product of the matrices $S,U$ in exactly one way. Consequently $G_{\mathrm{cf}}$ is the free semigroup on $s,u$, and its elements correspond bijectively to $\SL_2(\N)\setminus\{I\}$.
\end{lemma}

\begin{proof}
Let $M=\left(\begin{smallmatrix}\alpha&\beta\\ \gamma&\delta\end{smallmatrix}\right)\in\SL_2(\N)$, $M\neq I$. We claim that exactly one of the following holds: $\alpha\geq\gamma$ and $\beta\geq\delta$; or $\alpha\leq\gamma$ and $\beta\leq\delta$.

If $\alpha\ge\gamma+1$ and $\delta\geq\beta+1$, then $1=\alpha\delta-\beta\gamma\geq\beta+\gamma+1$, so $\beta=\gamma=0$ and $M=I$. If $\gamma\geq\alpha+1$ and $\beta\geq\delta+1$, then $\beta\gamma\ge\alpha\delta+\alpha+\delta+1>\alpha\delta$, contradicting $\det M=1$. So one of the two alternatives holds. Both cannot hold, since then $\alpha=\gamma$ and $\beta=\delta$, giving $\det M=0$.

In the first alternative $S^{-1}M\in\SL_2(\N)$, and in the second $U^{-1}M\in\SL_2(\N)$. Each step lowers the sum of the entries, so induction gives the factorization, and the dichotomy shows that the first letter is forced, which gives uniqueness. Two products of $S,U$ define the same LFT if and only if they are equal as matrices, since they agree up to sign and have nonnegative entries.
\end{proof}

\begin{proof}[Proof of Theorem~\ref{thm:A}(a)]
Let $J=\left(\begin{smallmatrix}0&1\\1&0\end{smallmatrix}\right)$ and $M^*=JM^{\mathsf T}J$. Then $S^*=S$ and $U^*=U$, and $(AB)^*=B^*A^*$. Hence, if $M=X_1\cdots X_k$ with $X_i\in\{S,U\}$, then $M^*=X_k\cdots X_1$ is the reversed word. For $M=\left(\begin{smallmatrix}\alpha&\beta\\ \gamma&\delta\end{smallmatrix}\right)$ one computes $M^*=\left(\begin{smallmatrix}\delta&\beta\\ \gamma&\alpha\end{smallmatrix}\right)$. By Lemma~\ref{lem:free}, $M$ is palindromic if and only if $M=M^*$, that is, $\alpha=\delta$.
\end{proof}

\begin{proof}[Proof of Theorem~\ref{thm:A}(b)]
Let $M\in\SL_2(\N)\setminus\{I\}$. If $M$ is a power of $S$ or of $U$, its fixed points in $[0,\infty]$ are $\infty$ or $0$, respectively. Otherwise $\beta,\gamma\geq1$, so $\alpha\delta=1+\beta\gamma\geq2$ and $\mathrm{tr}\,M=\alpha+\delta\geq3$. The fixed points are the roots of $\gamma x^2+(\delta-\alpha)x-\beta=0$, whose discriminant $(\mathrm{tr}\,M)^2-4$ is not a perfect square. Their product is $-\beta/\gamma<0$, so $M$ fixes a quadratic irrational $x>0$ with $x'<0$.

Conversely, let $x>0$ be a root of a primitive equation $Ax^2+Bx+C=0$ with nonsquare discriminant $D=B^2-4AC>0$, and suppose $x'<0$. Let $(t,v)$ be a solution of Pell's equation $t^2-Dv^2=4$ with $v\neq0$. Then
\[
M=\begin{pmatrix}(t-Bv)/2&-Cv\\ Av&(t+Bv)/2\end{pmatrix}\in\SL_2(\Z)
\]
is hyperbolic and fixes $x$ and $x'$. Replacing $M$ by $M^{-1}$ if necessary, $x$ is the attracting fixed point. The complement of $\{x',x\}$ in the circle $\Rhat$ consists of two $M$-invariant arcs, the one through $0$ and the one through $\infty$, and on each arc $M$ moves points toward $x$. Hence $0<M(0)<x<M(\infty)<\infty$. Since $M$ is an orientation-preserving homeomorphism of $\Rhat$ fixing $x$, it maps the arc $[0,\infty]$ onto $[M(0),M(\infty)]\subset(0,\infty)$. In particular, the pole $-\delta/\gamma$ is negative, and $\beta/\delta$ and $\alpha/\gamma$ are positive. These sign conditions force all entries of $M$ to have the same sign. After replacing $M$ by $-M$, we get $M\in\SL_2(\N)$, and so $x\in\Fix_{G_{\mathrm{cf}}}$ by Lemma~\ref{lem:free}. Finally, $0$ and $\infty$ are fixed by $u$ and $s$.
\end{proof}

We need Lagrange's theorem \eqref{eq:lagrange} for rational $q$, which is usually stated for integers. It follows quickly from Galois' theorem.

\begin{lemma}\label{lem:lagrange}
Let $q\in\Q$, $q>1$, $\sqrt q\notin\Q$, and $a_0=\lfloor\sqrt q\rfloor$. Then $\sqrt q=[a_0;\overline{a_1,\dots,a_n,2a_0}]$ for some $n\ge0$ with $a_i=a_{n+1-i}$, $1\leq i\le n$.
\end{lemma}

\begin{proof}
Let $x=\sqrt q$ and $y=x+a_0$. Then $y>1$ and $y'=a_0-x\in(-1,0)$, so $y$ is purely periodic by Galois' theorem. Write $y=[\overline{2a_0;a_1,\dots,a_n}]$; its first partial quotient is $\lfloor y\rfloor=2a_0$. By \eqref{eq:galois},
\[
[\overline{a_n;a_{n-1},\dots,a_1,2a_0}]=-\frac1{y'}=\frac1{x-a_0}=\frac{1}{y-2a_0}=[\overline{a_1;a_2,\dots,a_n,2a_0}].
\]
By uniqueness of continued fraction expansions, $a_i=a_{n+1-i}$ for all $i$, and $x=y-a_0=[a_0;\overline{a_1,\dots,a_n,2a_0}]$.
\end{proof}

\begin{proof}[Proof of Theorem~\ref{thm:A}(c)]
If $p\in G_{\mathrm{cf}}$ is palindromic, then by (a) its matrix has $\alpha=\delta$. If $p$ is not a power of $s$ or of $u$, its fixed point equation becomes $\gamma x^2=\beta$, so $x=\sqrt{\beta/\gamma}$. This is irrational by (b), because $\mathrm{tr}\,M\ge3$.

Conversely, let $x=\sqrt q$ be irrational. If $x<1$, then $1/x=\sqrt{1/q}>1$, and conjugation by $r$, which interchanges $s$ and $u$ and preserves palindromes, reduces this case to $x>1$. So assume $x>1$. By Lemma~\ref{lem:lagrange} and \eqref{eq:cfword},
\[
x=[a_0;a_1,\dots,a_n,a_0+x]=s^{a_0}rs^{a_1}r\cdots s^{a_n}r\,s^{a_0}(x).
\]
This word contains $n+1$ letters $r$. If $n$ is odd, then grouping $rs^{a_i}r=u^{a_i}$ for odd $i$ shows that $x$ is fixed by $s^{a_0}u^{a_1}s^{a_2}\cdots s^{a_{n-1}}u^{a_n}s^{a_0}$. This word is palindromic, since $(a_1,\dots,a_n)$ is palindromic and $u$ sits at the odd positions $i$ and $n+1-i$. If $n$ is even, use two periods instead. Put $(c_1,\dots,c_{2n+1})=(a_1,\dots,a_n,2a_0,a_1,\dots,a_n)$, which is a palindrome of odd length; then $x$ is fixed by the palindrome $s^{a_0}u^{c_1}s^{c_2}\cdots u^{c_{2n+1}}s^{a_0}$. For instance, $\sqrt2=[1;\overline{2}]$ is fixed by $su^2s=\left(\begin{smallmatrix}3&4\\2&3\end{smallmatrix}\right)$.
\end{proof}

\begin{remark}
The argument can be reversed. Let $x=[a_0;\overline{a_1,\dots,a_n,2a_0}]$ with $a_0\geq1$ and $(a_1,\dots,a_n)$ a palindrome. If $n$ is odd, put $(c_1,\dots,c_{2k-1})=(a_1,\dots,a_n)$; if $n$ is even, use two periods as in the proof above, $(c_1,\dots,c_{2k-1})=(a_1,\dots,a_n,2a_0,a_1,\dots,a_n)$. In both cases $x$ is fixed by the palindrome $p=s^{a_0}u^{c_1}s^{c_2}\cdots u^{c_{2k-1}}s^{a_0}$, and by (a) and the proof of (c), $x=\sqrt{\beta/\gamma}$, where $\beta,\gamma$ are the off-diagonal entries of the matrix of $p$. Thus Theorem~\ref{thm:A}(a) gives a short matrix proof of the \emph{converse} of Lagrange's theorem: a number whose continued fraction has the form \eqref{eq:lagrange} is the square root of a rational number.
\end{remark}

\section{Semigroups of affine transformations}\label{sec:affine}

The following classification was also obtained in \cite{J2010}.

\begin{theorem}[\cite{J2010}]\label{thm:class-aff}
Let $f,g$ be affine transformations of $\R$. The action of $\sg{f,g}$ on $\R$ is topologically transitive if and only if, up to order and after conjugation by an affine map, one of the following holds:
\begin{enumerate}[label=\textup{(\roman*)}]
\item $f(x)=x+1$ and $g(x)=x+u$ with $u<0$, $u\notin\Q$;
\item $f(x)=ax$ and $g(x)=bx+c$, where $c\in\{0,1\}$, $0<|a|<1<|b|$, and $a,b$ are not both positive; if $c=0$ we also require $\ln|a|/\ln|b|\notin\Q$;
\item $f(x)=ax$ and $g(x)=x+1$ with $a\in(-\infty,-1)\cup(-1,0)$.
\end{enumerate}
\end{theorem}

\begin{lemma}\label{lem:kron}
Let $A,B>0$ with $A/B\notin\Q$, let $N\geq0$, and let $j_0,n_0\in\{0,1\}$. Then $\{jA-nB:\ j,n\geq N,\ j\equiv j_0,\ n\equiv n_0 \pmod 2\}$ is dense in $\R$.
\end{lemma}

\begin{proof}
Let $T\in\R$, $\varepsilon>0$, and $T'=T-j_0A+n_0B$. Since $A/B$ is irrational, the numbers $2kA \bmod 2B$, $k\geq K$, are dense in $[0,2B)$ for every $K$ (Kronecker's theorem). Choose an integer $k\ge K$ and an integer $l$ with $|2kA-2lB-T'|<\varepsilon$, and put $j=2k+j_0$, $n=2l+n_0$. Then $|jA-nB-T|<\varepsilon$, and $l> (2kA-T'-\varepsilon)/2B$, so both $j$ and $n$ are at least $N$ once $K$ is large enough.
\end{proof}

\begin{lemma}\label{lem:orbit0}
In case \textup{(ii)} of Theorem~\ref{thm:class-aff} with $c=1$, the orbit of $0$ is dense in $\R$.
\end{lemma}

\begin{proof}
Let $K=\cl{\Orb_G(0)}$. It is closed and invariant under $f$ and $g$, and contains $1=g(0)$. Let $q^*=1/(1-b)$ be the fixed point of $g$, so $g^j(y)=q^*+b^j(y-q^*)$.

\emph{Irrational case} ($\ln|a|/\ln|b|\notin\Q$). We have $f^ng^j(1)=a^nq^*+a^nb^j(1-q^*)\in K$. Since $a$ and $b$ are not both positive, Lemma~\ref{lem:kron}, applied with $A=\ln|b|$, $B=\ln(1/|a|)$ and suitable parities, shows that for every $\lambda\neq0$ there are $n_k\to\infty$ and $j_k$ with $a^{n_k}b^{j_k}\to\lambda$. Hence $\lambda(1-q^*)\in K$ for all $\lambda$, and $K=\R$ because $1-q^*=-b/(1-b)\neq0$.

\emph{Rational case.} Here $|a|^m|b|^n=1$ for some $m,n\geq1$, so $T=f^{2m}g^{2n}$ is the translation $x\mapsto x+\tau$ with $\tau=a^{2m}(b^{2n}-1)/(b-1)\neq0$. Hence $f^kT^N(0)=N\tau a^k\in K$ for all integers $k,N\geq0$. If $a<0$, then for each $k$ these points form a grid of mesh $|\tau a^k|$ on the half-line $\tau a^k[0,\infty)$; letting $k\to\infty$ through even and odd values, the meshes tend to $0$ on both half-lines, so $K=\R$. If $a>0$, then $b<0$, so $b-1<0<b^{2n}-1$ and $\tau<0$, and the same argument gives $H:=(-\infty,0]=\tau[0,\infty)\subseteq K$. Then $g(H)=[1,\infty)$ and $f^kg(H)=[a^k,\infty)$, so $K\supseteq(-\infty,0]\cup\bigcup_{k\ge0}[a^k,\infty)$, whose closure is $\R$.
\end{proof}

\begin{theorem}\label{thm:aff-main}
Let $G=\sg{f,g}$ be a topologically transitive semigroup of affine maps of $\R$. If $G$ is commutative, then $\Fix_G$ is empty or equal to a single point. Otherwise $\mathsf P(x)$ holds for all $x\in\R$; in particular, $\PF_G$ is dense in $\R$.
\end{theorem}

\begin{proof}
We use the normal forms of Theorem~\ref{thm:class-aff}. In case (iii), $fg(x)=ax+a$ and $gf(x)=ax+1$, so the maps commute only if $a=1$. The same holds in case (ii) with $c=1$. Hence $G$ is commutative exactly in case (i), where the elements $x+m+nu$ with $(m,n)\neq(0,0)$ have no fixed points, and in case (ii) with $c=0$, where the elements $a^mb^nx$ satisfy $a^mb^n\ne1$ and fix only $0$.

\emph{Case (iii).} We verify $\mathsf P(x)$ directly for every $x$. Let $\mu\in G^1$, $\mu(y)=\alpha y+\beta$ with $\alpha\neq0$, and put $\varepsilon_l=a^{-l}$. For $l\geq1$ and $k\ge0$, the palindrome $f^lg^kf^l$ satisfies $f^lg^kf^l\mu(y)=a^{2l}(\alpha y+\beta)+a^lk$. Dividing the fixed point equation by $a^{2l}$ shows that $f^lg^kf^l\mu$ fixes
\[
y_{l,k}=\frac{\beta+\varepsilon_lk}{\varepsilon_l^2-\alpha},
\]
whenever $\varepsilon_l^2\neq\alpha$. Since $|a|\neq1$, either $\varepsilon_l\to0$ (if $|a|>1$) or $|\varepsilon_l|\to\infty$ (if $|a|<1$); in both cases $|\varepsilon_l|/|\varepsilon_l^2-\alpha|\to0$. Given $x\in\R$, let $N_l=x(\varepsilon_l^2-\alpha)-\beta$. Since $\varepsilon_l^2$ is monotone in $l$, $N_l$ is either eventually of constant sign or identically $0$. Because $a<0$, the sign of $\varepsilon_l$ alternates with the parity of $l$, so we can choose $l$ arbitrarily large with $\varepsilon_lN_l\ge0$. Put $k=\lfloor N_l/\varepsilon_l\rfloor\geq0$. Then
\[
|y_{l,k}-x|=\frac{|\varepsilon_l|\,\big|k-N_l/\varepsilon_l\big|}{|\varepsilon_l^2-\alpha|}\le\frac{|\varepsilon_l|}{|\varepsilon_l^2-\alpha|}\longrightarrow0.
\]
For $\mu=\id$ these are the fixed points $k/(a^{-l}-a^l)$ of the palindromes $f^lg^kf^l$.

\emph{Case (ii) with $c=1$.} Take $t=0$. For $\mu\in G^1$, $\mu(x)=\alpha x+\beta$, the palindrome $f^n$ gives $f^n\mu(x)=a^n\alpha x+a^n\beta$, with fixed point $a^n\beta/(1-a^n\alpha)\to0$. Hence $\mathsf P(0)$ holds, and $\Orb_G(0)$ is dense by Lemma~\ref{lem:orbit0}. Theorem~\ref{thm:transfer} completes the proof.
\end{proof}

\begin{remark}
On $\R$ the iterates $f^n(x)=a^nx$ converge to $0$ only pointwise, so Lemma~\ref{lem:base} is not available. This is why, in case (ii), we verify $\mathsf P(0)$ directly through the explicit fixed points of $f^n\mu$, and treat case (iii) without a base point. In the rational subcase of case (ii), $G$ may contain $\id$; for example, with $a=-\tfrac12$, $b=2$ one has $(fg)^2=\id$.
\end{remark}

\begin{theorem}\label{thm:aff-converse}
Let $G=\sg{f,g}$ be a semigroup of affine maps of $\R$ with $\id\notin G$. If $\Fix_G$ is dense in $\R$, then $G$ is topologically transitive.
\end{theorem}

\begin{proof}
Write $f(x)=ax+d$ and $g(x)=bx+c$. If $a=b=1$, every element is a translation different from $\id$, so $\Fix_G=\emptyset$. We may therefore assume $a\neq1$, and after conjugating by a translation, $d=0$. If $c=0$, then every element fixes $0$ and has no other fixed point (otherwise it would be $\id$). So $c\neq0$, and after conjugating by $x\mapsto cx$ we have
\[
f(x)=ax,\qquad g(x)=bx+1,\qquad a\neq 1.
\]
Note that $a,b\neq-1$, since otherwise $f^2=\id$ or $g^2=\id$.

\emph{Case $b=1$.} If $a>0$, then all elements have the form $a^mx+\sigma$ with $\sigma\geq0$. Their fixed points $\sigma/(1-a^m)$ all have the sign of $1-a$, so $\Fix_G$ is not dense. Hence $a<0$, and we are in case (iii) of Theorem~\ref{thm:class-aff}.

\emph{Case $b\neq1$.} The point $1/(1-b)$ is fixed by $g$, and conjugating it to $0$ shows that the roles of $f$ and $g$ are symmetric. So we may assume $|a|\leq|b|$; as noted, $|b|\neq1$, and $|a|=1$ would force $a=-1$.

(1) $0<|a|\leq|b|<1$. An element $\nu x+\sigma\neq\id$ satisfies $|\nu|\leq|b|$ and, by induction on word length, $|\sigma|\le 1/(1-|b|)$. Its fixed point is bounded by $|\sigma|/(1-|\nu|)\le (1-|b|)^{-2}$, so $\Fix_G$ is bounded.

(2) $1<|a|\leq|b|$. Every element can be written $a^mb^nx+\sigma$. By induction on word length,
\[
|\sigma|\leq|a|^m\frac{|b|^n-1}{|b|-1}.
\]
Indeed, composing with $f$ multiplies both sides by $|a|$. Composing with $g$ gives $|b\sigma+1|\le 1+|b||a|^m\frac{|b|^n-1}{|b|-1}\le|a|^m\frac{|b|^{n+1}-1}{|b|-1}$, using $|a|^m\geq1$. If $n\ge1$, then $|1-a^mb^n|\geq|a|^m(|b|^n-1)$, so every fixed point satisfies $|\sigma/(1-a^mb^n)|\leq1/(|b|-1)$. If $n=0$, the element $a^m x$ fixes only $0$. So $\Fix_G$ is bounded.

(3) $0<a<1<b$. Let $p=1/(1-b)<0$ be the fixed point of $g$. All elements of $G$ are increasing. Since $f(p)=ap>p$, $g(p)=p$, $f(0)=0$ and $g(0)=1>0$, induction gives $h(p)\geq p$ and $h(0)\geq0$ for every $h\in G$. If some $h\in G$ had a fixed point $y\in(p,0)$, the affine function $h(x)-x$ would be $\geq0$ at $p$ and at $0$ and would vanish at the interior point $y$. It would then vanish identically, so $h=\id$, which is excluded. Hence $\Fix_G\cap(p,0)=\emptyset$.

(4) In the remaining case, $0<|a|<1<|b|$ with $a,b$ not both positive, and we are in case (ii) of Theorem~\ref{thm:class-aff} with $c=1$.

In cases (1)--(3), $\Fix_G$ is not dense. In the remaining cases, $G$ is transitive.
\end{proof}

\begin{remark}
In case (3), unlike cases (1) and (2), $\Fix_G$ is unbounded, so non-density must come from a gap rather than a bound. Indeed, $f^mg^n$ has the fixed point $-a^m\frac{b^n-1}{b-1}\big/(a^mb^n-1)$.
\begin{itemize}
\item If $\ln a/\ln b\notin\Q$, one can let $a^mb^n\downarrow1$ with $m,n\to\infty$, and these fixed points tend to $-\infty$.
\item If $a^mb^n=1$ for some $m,n\geq1$, then $T=f^mg^n$ is the translation by $\tau=a^m(b^n-1)/(b-1)>0$. The element $gT^N$ has the fixed point $-(bN\tau+1)/(b-1)$, which tends to $-\infty$ as $N\to\infty$.
\end{itemize}
In the same case, the estimate $|\sigma|\le |a|^m(|b|^n-1)/(|b|-1)$ from case (2) fails, since $gf(x)=abx+1$ has $\sigma=1>a$.
\end{remark}

\begin{proof}[Proof of Theorem~\ref{thm:C}]
(i) and (ii) are Theorem~\ref{thm:aff-main}. For (iii), $\Fix_G$ dense implies transitivity by Theorem~\ref{thm:aff-converse}, and then non-commutativity by (ii). The converse is (i).
\end{proof}

\section{Devaney chaos}\label{sec:devaney}

\begin{definition}
Let $G$ be a semigroup of continuous self-maps of a metric space $(X,d)$. The action is \emph{sensitive} if there is $\delta>0$ such that for every $x\in X$ and every neighborhood $V$ of $x$ there are $y\in V$ and $f\in G$ with $d(f(x),f(y))>\delta$. The action is \emph{Devaney chaotic} if it is topologically transitive, $\Fix_G$ is dense, and it is sensitive.
\end{definition}

For a single map on an infinite metric space, sensitivity follows from the other two conditions \cite{Banks}; for the relations between Devaney's definition and other notions of chaos, such as that of Li and Yorke \cite{LY}, see \cite{AK}. For semigroups, sensitivity does not follow from the other two conditions. The semigroups of Theorem~\ref{thm:contracting} are transitive and have dense (palindromic) fixed points by Corollary~\ref{cor:contracting}, but they are not sensitive, because all their elements are distance non-increasing. Sensitivity depends on the metric. However, on a compact space it is invariant under conjugation: if $\theta:X\to Y$ is a homeomorphism of compact metric spaces, then $\theta$ is uniformly continuous. So, given a sensitivity constant $\delta$ for $\hat G$ on $Y$, choose $\delta'>0$ with $d_X(p,q)\le\delta'\Rightarrow d_Y(\theta p,\theta q)\le\delta$; then $\delta'$ is a sensitivity constant for $G$ on $X$. By symmetry, the converse also holds. The other two conditions are invariant under conjugation in general (Remark~\ref{rem:conj}).

\begin{theorem}\label{thm:nonsens}
Let $I$ be a bounded interval, and let $G$ be the semigroup of all LFTs $f$ with $f(I)\subseteq I$. Then the action of $G$ on $I$ is not sensitive. In particular, the actions in Theorem~\ref{thm:lft-main}, transported to a bounded interval, are not Devaney chaotic.
\end{theorem}

\begin{proof}
By an affine conjugation, which preserves sensitivity up to a constant factor, we may assume $\cl I=[0,1]$. Every $f\in G$ extends continuously to $[0,1]$ and has no pole there, so $f$ is convex or concave on $[0,1]$. Suppose $\delta\in(0,1)$ is a sensitivity constant; constants $\ge1$ are impossible. Apply sensitivity at $x=\tfrac12$ with $V=(\tfrac12-\tfrac\delta2,\tfrac12+\tfrac\delta2)$ to get $y\in V$ and $f\in G$ with $|f(y)-f(\tfrac12)|>\delta$. Let $x_1<x_2$ be the points $\tfrac12$ and $y$, and let $\ell$ be the secant line through $(x_i,f(x_i))$. Its slope $m$ satisfies $|m|>2$. Suppose $m>0$. The case $m<0$ follows by applying the argument below to the function $1-f$, which also maps $[0,1]$ into $[0,1]$, is convex or concave, and has secant slope $-m$; it is not required to belong to $G$. Then $f(x_2)>f(x_1)+\delta\geq\delta$, $1-x_2>\tfrac12-\tfrac\delta2$ and $x_1>\tfrac12-\tfrac\delta2$.

If $f$ is convex, then $f\ge\ell$ on $[x_2,1]$, so
\[
f(1)\geq f(x_2)+m(1-x_2)>\delta+2\left(\tfrac12-\tfrac\delta2\right)=1.
\]
If $f$ is concave, then $f\le\ell$ on $[0,x_1]$, so
\[
f(0)\le f(x_1)-mx_1<(1-\delta)-2\left(\tfrac12-\tfrac\delta2\right)=0.
\]
Both contradict $f([0,1])\subseteq[0,1]$.
\end{proof}

\begin{remark}
Boundedness is essential, since sensitivity is not a conjugacy invariant on non-compact spaces. On $I=[0,\infty)$ with the Euclidean metric, the LFT $x\mapsto2x$ alone already gives a sensitive action.
\end{remark}

\begin{example}[A Devaney chaotic $2$-generator action]
Let $C_0[0,1]$ be the group of increasing homeomorphisms of $[0,1]$ with the uniform metric $d(f,g)=\max|f-g|$. Knichal \cite{Knichal}, continuing work with Jarn\'ik \cite{JK} on superpositions (that is, finite compositions) of continuous functions, found $\varphi,\psi\in C_0[0,1]$ such that the semigroup $\sg{\varphi,\psi}$ of finite compositions of $\varphi$ and $\psi$ is dense in $C_0[0,1]$. We claim that the action of $\sg{\varphi,\psi}$ on $[0,1]$ is Devaney chaotic.

\emph{Transitivity.} Given open $U,V$, pick $x\in U\cap(0,1)$ and $z\in V\cap(0,1)$. Take $h\in C_0[0,1]$ with $h(x)=z$, and approximate $h$ uniformly by an element of the semigroup.

\emph{Dense fixed points.} Given $x\in(0,1)$ and small $\varepsilon>0$, take $h\in C_0[0,1]$ with $h(x-\varepsilon)>x-\varepsilon$ and $h(x+\varepsilon)<x+\varepsilon$. Any $f$ in the semigroup that is close enough to $h$ satisfies the same inequalities, and so has a fixed point in $(x-\varepsilon,x+\varepsilon)$ by the intermediate value theorem.

\emph{Sensitivity with $\delta=\tfrac15$.} Let $x\in[0,1]$, let $V$ be a neighborhood of $x$, and pick $y\in V$ with $y\neq x$. There is $h\in C_0[0,1]$ with $|h(x)-h(y)|\geq\tfrac12$ (e.g.\ sending the smaller of $x,y$ to at most $\tfrac14$ and the larger to at least $\tfrac34$). Choose $f$ in the semigroup with $d(f,h)<\tfrac18$. Then $|f(x)-f(y)|\geq\tfrac12-\tfrac14>\tfrac15$.
\end{example}

\subsection*{Acknowledgement}
In preparing this revision, the author used Claude, an AI assistant developed by Anthropic. It was used to typeset the paper in LaTeX, to check the proofs and suggest corrections, to draft expository passages and some of the extended arguments, and to test several claims numerically. All mathematical content was reviewed by the author, who takes full responsibility for the paper.

\end{document}